\documentclass[a4paper, reqno]{amsart}
\usepackage[a4paper, margin=1.2in]{geometry}
\usepackage[T1]{fontenc}
\usepackage{lmodern}
\usepackage{amsmath,amssymb,amsthm,mathtools}
\usepackage{microtype}
\usepackage{xcolor}
\usepackage{tikz}
\usetikzlibrary{matrix,calc}
\usepackage{enumitem}
\usepackage[colorlinks=true,linkcolor=blue!55!black,citecolor=teal!65!black,urlcolor=blue!55!black]{hyperref}

\theoremstyle{plain}
\newtheorem{theorem}{Theorem}
\newtheorem{lemma}{Lemma}[section]
\newtheorem{proposition}[lemma]{Proposition}

\theoremstyle{definition}

\newtheorem*{example*}{Example}
\newtheorem*{claim}{Claim}

\newcommand{\tok}[1]{\tikz[baseline=(X.base)]{%
  \node[inner sep=0pt](X){$#1$};%
  \draw[overlay,red!80!black,line width=0.5pt]
    let \p1=($(X.east)-(X.west)$) in
    (X.center) ellipse ({max(0.62em,0.5*\x1+0.3em)} and 0.62em);}}

\numberwithin{equation}{section}

\newcommand{\Z}{\mathbb{Z}}
\newcommand{\ov}{\overline{v}}
\newcommand{\uv}{\underline{v}}

\title{A polynomial lower bound for halving pseudolines}
\author{Andreas~F.~Holmsen}
\author{Dohyeon Lee}
\date{\today}
\thanks{Both authors were supported by the Institute for Basic Science (IBS-R029-C1). The second author was also supported by the National Research Foundation of Korea (NRF) grant funded by the Korea government (MSIT) (RS-2026-25473635).}

\address{\noindent Department of Mathematical Sciences,  KAIST, 
 Daejeon, South Korea \and Discrete Mathematics Group,  Institute for Basic Sciences (IBS), Daejeon, South Korea. }
\email{andreash@kaist.edu}
\email{dohyeon@kaist.ac.kr}

\begin{document}

\begin{abstract}
We construct simple arrangements of $n=2r$ pseudolines with $\Omega(n^\gamma)$ halving crossings, 
where $\gamma=\log 26/\log 13 = 1.2702 \cdots$. 
This is the first polynomial improvement over the previous lower bounds of the form $n\,e^{\Omega(\sqrt{\log n})}$.  
\end{abstract}

\maketitle

%==============================================================================
\section{Introduction}\label{sec:intro}
%==============================================================================
\paragraph{\textbf{The main result}}
The \emph{halving set problem}, introduced by Lov\'asz~\cite{Lov71} and
Erd\H{o}s--Lov\'asz--Simmons--Straus~\cite{ELSS73}, asks for the maximum number of \emph{halving lines}
of a set of $n=2r$ points in the plane, no three on a line, where a halving line is a line through two
points of the set with exactly $r-1$ of the remaining points on each side. We denote this
maximum by $H(n)$.
This is a classical question in discrete geometry (see~\cite[Ch.~11]{Mat02}), 
and Dey's celebrated upper bound~\cite{Dey98} is $H(n)=O(n^{4/3})$. 
An improvement to $O(n^{4/3-\varepsilon})$ appeared in OpenAI's October 2026 dump of unrefereed manuscripts, 
and in December 2026 Gu~\cite{Gu26} announced, in a preprint, a nearly linear upper bound of $H(n)\le n^{1+o(1)}$. 
For lower bounds, the best known construction, due to T\'oth~\cite{Toth01} with a simplification by Nivasch~\cite{Niv08}, 
shows that $H(n)\ge n\exp(\Omega(\sqrt{\log n}))$.

In the equivalent dual formulation, one asks for the maximum number of \emph{halving crossings} in a simple
arrangement of $n=2r$ non-vertical lines, that is, an arrangement in which no two lines are parallel
and no three pass through a point; a crossing is halving if equally many of the remaining $n-2$
lines pass above it as below it. The same question makes sense for the more general class of arrangements of
\emph{pseudolines}~\cite{FG17}, that is, families of $x$-monotone curves any two of which cross
exactly once. Again the arrangement is simple if no three curves pass through a point. We denote by $\widetilde{H}(n)$
the maximum number of halving crossings in a simple arrangement of $n$ pseudolines; this is the
quantity we study in this paper. Since every simple line arrangement is a simple pseudoline
arrangement, $H(n)\le\widetilde{H}(n)$. Dey's bound also holds for pseudolines~\cite{SS03, TT03},
so $\widetilde{H}(n)=O(n^{4/3})$, while the more recent improvements rely on the geometry of
straight lines. For lower bounds, Klawe, Paterson and Pippenger~\cite{KPP82} found
$\widetilde{H}(n)\ge n\exp(\Omega(\sqrt{\log n}))$ in unpublished work, before T\'oth achieved the
same bound with straight lines.

Our main result is the first polynomial lower bound
for $\widetilde{H}(n)$.

\begin{theorem}\label{thm:main}
For every even $n\ge2$,
\[
  \widetilde{H}(n)\ \ge\ \Bigl(\frac{n}{46}\Bigr)^{\gamma},
  \qquad
  \gamma=\frac{\log 26}{\log 13}  = 1.2702 \cdots.
\]
\end{theorem}

In view of Gu's announced bound $H(n)\le n^{1+o(1)}$, Theorem~\ref{thm:main} shows a polynomial gap between 
$H(n)$ and $\widetilde{H}(n)$: for halving crossings, arrangements of lines and of pseudolines behave
genuinely differently.

\medskip

\paragraph{\textbf{A reduction}}
A binary matrix is \emph{simple} if its columns are distinct, 
and a binary matrix with $n=2r$ rows is \emph{balanced} if every column contains equally many $\mathtt{1}$s and $\mathtt{0}$s. 
A \emph{submatrix} is obtained by selecting some rows and some columns,
which keep their relative order but need not be consecutive. 
We say that a binary matrix is \emph{$I_2$-free} if it has no submatrix equal to
\[
  I_2=\begin{pmatrix}\mathtt{1} & \mathtt{0}\\ \mathtt{0}& \mathtt{1}\end{pmatrix}.
\]
Let $F(n)$ denote the maximum number of columns of a simple, balanced, 
$I_2$-free binary matrix with $n = 2r$ rows.  Without the balance condition, determining this
maximum is an instance of the extremal problems for simple binary matrices with a forbidden ordered
submatrix studied by Anstee and F\"uredi~\cite{AF86}. It is the
requirement that every column has equally many $\mathtt{1}$s and $\mathtt{0}$s that makes the determination of $F(n)$
different.

Our proof of Theorem~\ref{thm:main} relies on the
following fact, which goes back to the work of
Leclerc and Zelevinsky on strongly separated
families~\cite{LZ98}:
\begin{equation}\label{eq:reduction}
  \widetilde{H}(n)=F(n)-1 .
\end{equation}
In one direction, take a simple arrangement of $n$ pseudolines and order the rows by the levels at
which the pseudolines start, the highest on top. At the start and after each halving crossing, record
which pseudolines lie in the bottom half, that is, at the $r$ lowest levels. Each halving crossing
exchanges one pseudoline between the two halves. It is easily seen that if the matrix formed by the
incidence vectors of the resulting sets (in the given order) contained a copy of $I_2$, then two of
the pseudolines would cross twice. Thus the matrix obtained in this way is simple, balanced, and
$I_2$-free.

\begin{figure}[ht]
\centering
\begin{tikzpicture}[x=0.42cm,y=0.45cm]
\draw[line width=0.6pt] (0,1) -- (8.25,1) -- (8.75,2) -- (9.25,2) -- (9.75,3) -- (12.25,3) -- (12.75,4) -- (13.25,4) -- (13.75,5) -- (14.25,5) -- (14.75,6) -- (15.25,6) -- (15.75,7) -- (16.25,7) -- (16.75,8) -- (17.25,8) -- (17.75,9) -- (18.25,9) -- (18.75,10) -- (29,10);
\draw[line width=0.6pt] (0,2) -- (7.25,2) -- (7.75,3) -- (8.25,3) -- (8.75,4) -- (11.25,4) -- (11.75,5) -- (12.25,5) -- (12.75,6) -- (14.25,6) -- (14.75,5) -- (16.25,5) -- (16.75,6) -- (17.25,6) -- (17.75,7) -- (18.25,7) -- (18.75,8) -- (19.25,8) -- (19.75,9) -- (29,9);
\draw[line width=0.6pt] (0,3) -- (6.25,3) -- (6.75,4) -- (7.25,4) -- (7.75,5) -- (8.25,5) -- (8.75,6) -- (9.25,6) -- (9.75,7) -- (15.25,7) -- (15.75,6) -- (16.25,6) -- (16.75,5) -- (18.25,5) -- (18.75,6) -- (19.25,6) -- (19.75,7) -- (20.25,7) -- (20.75,8) -- (29,8);
\draw[line width=0.6pt] (0,4) -- (5.25,4) -- (5.75,5) -- (6.25,5) -- (6.75,6) -- (8.25,6) -- (8.75,5) -- (10.25,5) -- (10.75,6) -- (12.25,6) -- (12.75,5) -- (13.25,5) -- (13.75,4) -- (21.25,4) -- (21.75,5) -- (22.25,5) -- (22.75,6) -- (23.25,6) -- (23.75,7) -- (29,7);
\draw[line width=0.6pt] (0,5) -- (0.25,5) -- (0.75,6) -- (1.25,6) -- (1.75,7) -- (2.25,7) -- (2.75,8) -- (16.25,8) -- (16.75,7) -- (17.25,7) -- (17.75,6) -- (18.25,6) -- (18.75,5) -- (20.25,5) -- (20.75,6) -- (22.25,6) -- (22.75,5) -- (24.25,5) -- (24.75,6) -- (29,6);
\draw[line width=0.6pt] (0,6) -- (0.25,6) -- (0.75,5) -- (2.25,5) -- (2.75,6) -- (3.25,6) -- (3.75,7) -- (9.25,7) -- (9.75,6) -- (10.25,6) -- (10.75,5) -- (11.25,5) -- (11.75,4) -- (12.25,4) -- (12.75,3) -- (22.25,3) -- (22.75,4) -- (25.25,4) -- (25.75,5) -- (29,5);
\draw[line width=0.6pt] (0,7) -- (1.25,7) -- (1.75,6) -- (2.25,6) -- (2.75,5) -- (4.25,5) -- (4.75,6) -- (6.25,6) -- (6.75,5) -- (7.25,5) -- (7.75,4) -- (8.25,4) -- (8.75,3) -- (9.25,3) -- (9.75,2) -- (23.25,2) -- (23.75,3) -- (26.25,3) -- (26.75,4) -- (29,4);
\draw[line width=0.6pt] (0,8) -- (2.25,8) -- (2.75,7) -- (3.25,7) -- (3.75,6) -- (4.25,6) -- (4.75,5) -- (5.25,5) -- (5.75,4) -- (6.25,4) -- (6.75,3) -- (7.25,3) -- (7.75,2) -- (8.25,2) -- (8.75,1) -- (24.25,1) -- (24.75,2) -- (27.25,2) -- (27.75,3) -- (29,3);
\draw[line width=0.6pt] (0,9) -- (17.25,9) -- (17.75,8) -- (18.25,8) -- (18.75,7) -- (19.25,7) -- (19.75,6) -- (20.25,6) -- (20.75,5) -- (21.25,5) -- (21.75,4) -- (22.25,4) -- (22.75,3) -- (23.25,3) -- (23.75,2) -- (24.25,2) -- (24.75,1) -- (28.25,1) -- (28.75,2) -- (29,2);
\draw[line width=0.6pt] (0,10) -- (18.25,10) -- (18.75,9) -- (19.25,9) -- (19.75,8) -- (20.25,8) -- (20.75,7) -- (23.25,7) -- (23.75,6) -- (24.25,6) -- (24.75,5) -- (25.25,5) -- (25.75,4) -- (26.25,4) -- (26.75,3) -- (27.25,3) -- (27.75,2) -- (28.25,2) -- (28.75,1) -- (29,1);
\draw[red!80!black,line width=0.7pt] (0.5,5.5) circle (0.18cm);
\draw[red!80!black,line width=0.7pt] (2.5,5.5) circle (0.18cm);
\draw[red!80!black,line width=0.7pt] (4.5,5.5) circle (0.18cm);
\draw[red!80!black,line width=0.7pt] (6.5,5.5) circle (0.18cm);
\draw[red!80!black,line width=0.7pt] (8.5,5.5) circle (0.18cm);
\draw[red!80!black,line width=0.7pt] (10.5,5.5) circle (0.18cm);
\draw[red!80!black,line width=0.7pt] (12.5,5.5) circle (0.18cm);
\draw[red!80!black,line width=0.7pt] (14.5,5.5) circle (0.18cm);
\draw[red!80!black,line width=0.7pt] (16.5,5.5) circle (0.18cm);
\draw[red!80!black,line width=0.7pt] (18.5,5.5) circle (0.18cm);
\draw[red!80!black,line width=0.7pt] (20.5,5.5) circle (0.18cm);
\draw[red!80!black,line width=0.7pt] (22.5,5.5) circle (0.18cm);
\draw[red!80!black,line width=0.7pt] (24.5,5.5) circle (0.18cm);
\node[left,font=\scriptsize] at (-0.1,1) {1};
\node[right,font=\scriptsize] at (29.1,1) {10};
\node[left,font=\scriptsize] at (-0.1,2) {2};
\node[right,font=\scriptsize] at (29.1,2) {9};
\node[left,font=\scriptsize] at (-0.1,3) {3};
\node[right,font=\scriptsize] at (29.1,3) {8};
\node[left,font=\scriptsize] at (-0.1,4) {4};
\node[right,font=\scriptsize] at (29.1,4) {7};
\node[left,font=\scriptsize] at (-0.1,5) {5};
\node[right,font=\scriptsize] at (29.1,5) {6};
\node[left,font=\scriptsize] at (-0.1,6) {6};
\node[right,font=\scriptsize] at (29.1,6) {5};
\node[left,font=\scriptsize] at (-0.1,7) {7};
\node[right,font=\scriptsize] at (29.1,7) {4};
\node[left,font=\scriptsize] at (-0.1,8) {8};
\node[right,font=\scriptsize] at (29.1,8) {3};
\node[left,font=\scriptsize] at (-0.1,9) {9};
\node[right,font=\scriptsize] at (29.1,9) {2};
\node[left,font=\scriptsize] at (-0.1,10) {10};
\node[right,font=\scriptsize] at (29.1,10) {1};
\end{tikzpicture}
\caption{A wiring diagram of $10$ pseudolines. Its
$13$ halving crossings, the most possible for $10$
wires, lie between the fifth and sixth level from
the bottom and are circled.}
\label{fig:wiring}
\end{figure}
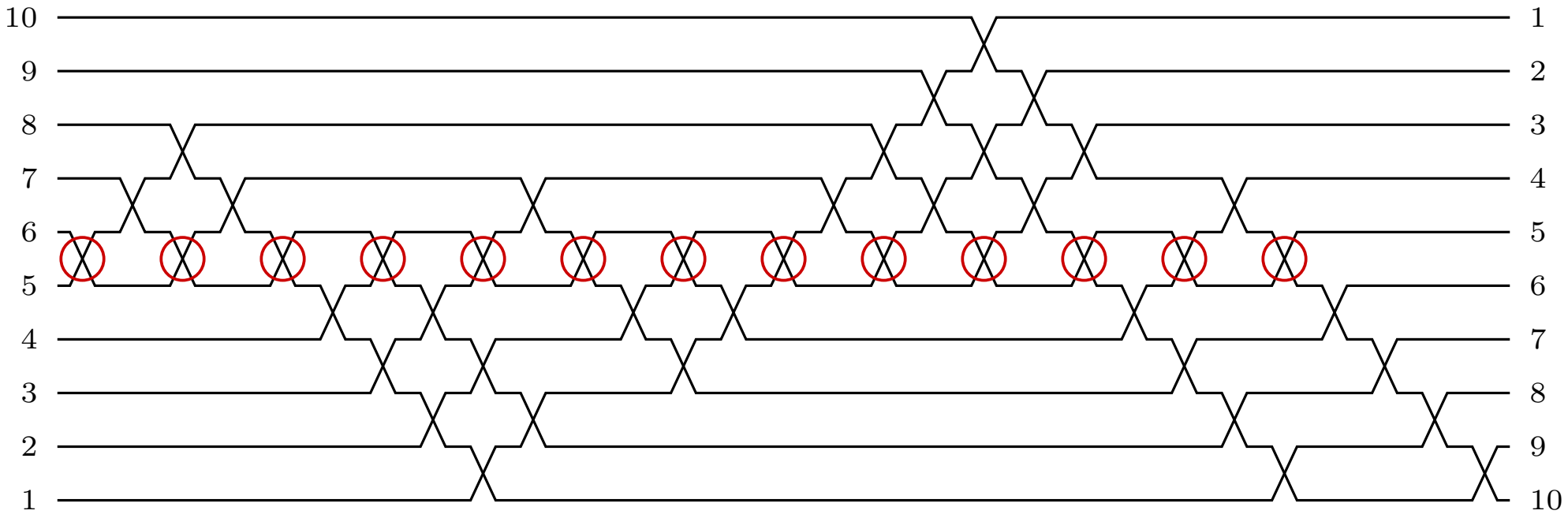

For example, Figure~\ref{fig:wiring} shows an arrangement of $10$ pseudolines, 
drawn as a wiring diagram, whose $13$ halving crossings are the
crossings between levels $5$ and $6$; Figure~\ref{fig:wiring-matrix} shows the
corresponding matrix with $14$ columns.

\begin{figure}[ht]
\centering
\begin{tikzpicture}
  \matrix (m) [matrix of math nodes,
    nodes={minimum width=1.2em, minimum height=1.1em, inner sep=1pt, anchor=center},
    column sep=0.15em, row sep=0.05em,
    left delimiter=(, right delimiter=)] {
    \mathtt{0} & \mathtt{0} & \mathtt{0} & \mathtt{0} & \mathtt{0} & \mathtt{0} & \mathtt{0} & \mathtt{0} & \mathtt{0} & \mathtt{0} & \mathtt{0} & \mathtt{0} & \mathtt{0} & \mathtt{1} \\
    \mathtt{0} & \mathtt{0} & \mathtt{0} & \mathtt{0} & \mathtt{0} & \mathtt{0} & \mathtt{0} & \mathtt{0} & \mathtt{0} & \mathtt{0} & \mathtt{0} & \mathtt{1} & \mathtt{1} & \mathtt{1} \\
    \mathtt{0} & \mathtt{0} & \mathtt{0} & \mathtt{1} & \mathtt{1} & \mathtt{1} & \mathtt{1} & \mathtt{1} & \mathtt{1} & \mathtt{1} & \mathtt{1} & \mathtt{1} & \mathtt{1} & \mathtt{1} \\
    \mathtt{0} & \mathtt{0} & \mathtt{1} & \mathtt{0} & \mathtt{1} & \mathtt{1} & \mathtt{1} & \mathtt{1} & \mathtt{1} & \mathtt{1} & \mathtt{1} & \mathtt{1} & \mathtt{1} & \mathtt{1} \\
    \mathtt{0} & \mathtt{1} & \mathtt{0} & \mathtt{0} & \mathtt{0} & \mathtt{0} & \mathtt{1} & \mathtt{1} & \mathtt{1} & \mathtt{1} & \mathtt{1} & \mathtt{1} & \mathtt{1} & \mathtt{1} \\
    \mathtt{1} & \mathtt{0} & \mathtt{0} & \mathtt{0} & \mathtt{0} & \mathtt{0} & \mathtt{0} & \mathtt{0} & \mathtt{0} & \mathtt{0} & \mathtt{1} & \mathtt{0} & \mathtt{1} & \mathtt{0} \\
    \mathtt{1} & \mathtt{1} & \mathtt{1} & \mathtt{1} & \mathtt{0} & \mathtt{1} & \mathtt{0} & \mathtt{1} & \mathtt{1} & \mathtt{1} & \mathtt{1} & \mathtt{1} & \mathtt{0} & \mathtt{0} \\
    \mathtt{1} & \mathtt{1} & \mathtt{1} & \mathtt{1} & \mathtt{1} & \mathtt{0} & \mathtt{0} & \mathtt{0} & \mathtt{0} & \mathtt{1} & \mathtt{0} & \mathtt{0} & \mathtt{0} & \mathtt{0} \\
    \mathtt{1} & \mathtt{1} & \mathtt{1} & \mathtt{1} & \mathtt{1} & \mathtt{1} & \mathtt{1} & \mathtt{0} & \mathtt{1} & \mathtt{0} & \mathtt{0} & \mathtt{0} & \mathtt{0} & \mathtt{0} \\
    \mathtt{1} & \mathtt{1} & \mathtt{1} & \mathtt{1} & \mathtt{1} & \mathtt{1} & \mathtt{1} & \mathtt{1} & \mathtt{0} & \mathtt{0} & \mathtt{0} & \mathtt{0} & \mathtt{0} & \mathtt{0} \\
  };
  \foreach \w [count=\i] in {10,9,...,1}
    \node[anchor=east,font=\scriptsize] at ([xshift=-10pt]m-\i-1.west) {\w};
  \foreach \c [evaluate=\c as \t using int(\c-1)] in {1,...,14}
    \node[font=\scriptsize, anchor=south] at ([yshift=3pt]m-1-\c.north) {$\t$};
\end{tikzpicture}
\caption{The balanced $I_2$-free binary matrix of the wiring diagram in
Figure~\ref{fig:wiring}. Row $w$ belongs to wire $w$, and column $j$ records
which wires lie in the bottom half after the first $j$ halving crossings.}
\label{fig:wiring-matrix}
\end{figure}

Conversely, take a simple, balanced, $I_2$-free matrix with $n=2r$ rows and
$m$ columns, and number its rows from the bottom. We may assume that the first
column has its $\mathtt{1}$s in the bottom $r$ rows, since adding such a column in front
creates no copy of $I_2$. We may also assume that any two consecutive columns
differ in exactly two rows: between two consecutive columns that differ in more
than two rows, insert columns that replace the disappearing $\mathtt{1}$s one at a
time, from the top down, by the appearing $\mathtt{1}$s, from the bottom up; it is easily
seen that the matrix stays $I_2$-free.

Identify each column with the set of rows containing its $\mathtt{1}$s, an $r$-element subset
of $\{1,\dots,n\}$. Since the matrix is $I_2$-free, these sets are pairwise
strongly separated in the sense of Leclerc and Zelevinsky~\cite{LZ98}, 
and passing from one column to the next replaces one element by a larger one.
By~\cite[Proposition~2.3]{GGJNP24}, such a sequence arises from a reduced word in which the middle
generator $s_r$ occurs once for each step. Extending this word to a reduced word of the longest element
of $S_n$, and drawing its wiring diagram, gives a simple arrangement of $n$ pseudolines with at least
$m-1$ halving crossings. Together with the first direction, this proves~\eqref{eq:reduction}.

\medskip

By~\eqref{eq:reduction}, Theorem~\ref{thm:main} is
equivalent to the following lower bound for $F(n)$.

\begin{theorem}\label{thm:matrix}
For every even $n\ge2$,
\[
  F(n)\ \ge\ 1+\Bigl(\frac{n}{46}\Bigr)^{\gamma}.
\]
\end{theorem}

Our approach differs from the earlier constructions~\cite{Toth01,Niv08}.
These start from an arrangement and multiply it recursively, so as to
increase the number of halving crossings as much as possible. We instead start
from the halving crossings: a binary word prescribes the sequence of columns, and
only afterwards do we choose the rows, as few as possible, needed to accommodate them.

%==============================================================================
\section{The matrix construction}\label{sec:construction}
%==============================================================================

Here we describe how to build $I_2$-free matrices from binary words. Each new column
arises from the previous one by a single $\mathtt{1}$ migrating up into the next block of rows,
and a binary word encodes the sequence of migrations. At the end of the section we
define a specific family of words and reduce Theorem~\ref{thm:matrix} to a statement
about their matrices.

\medskip

\paragraph{\textbf{Blocks and columns}}
Our matrix is built column by column. Before we start, its rows are grouped together into consecutive \emph{blocks},
whose sizes are chosen below.
We adopt the convention that blocks are labeled by integers that increase from bottom to top, 
so block $i+1$ lies directly above block $i$. 
(Think of the labels as running up the $y$-axis; negative labels are allowed.)
In a given column, within each block, the $\mathtt{1}$s are grouped together below all the $\mathtt{0}$s of that block.
A column is therefore determined by how many $\mathtt{1}$s each block contains.

\medskip

\paragraph{\textbf{Migration}}
We index the columns of the matrix by $t=0,1,2,\dots, M$, so that the matrix has $M+1$ columns. 
For each $t = 1, 2, \dots, M$, column $t$ arises from column $t-1$ 
by a single $\mathtt{1}$ migrating from some block $q$ up to block $q+1$: 
the top $\mathtt{1}$ of block $q$ becomes a $\mathtt{0}$, and the bottom $\mathtt{0}$ of block $q+1$
becomes a $\mathtt{1}$. (See Figure~\ref{fig:move}.)
The sequence of these $M$ migrations, recorded by the blocks from which the $\mathtt{1}$s migrate, is called the 
\emph{migration sequence}.
This rule implies that every column
contains the same number of $\mathtt{1}$s. Moreover,  
the sum of the labels of the blocks containing the $\mathtt{1}$s, counted with multiplicity, increases by one with each migration; hence all columns are distinct.

\begin{figure}[ht]
\centering
\begin{tikzpicture}
  \def\x{\cdot}
  \matrix (m) [
    matrix of math nodes,
    nodes={minimum width=1.2em, minimum height=1.1em, inner sep=1pt, anchor=center},
    column sep=0.15em, row sep=0.05em,
    left delimiter=(, right delimiter=)
  ] {
    \x & \x & \x & \mathtt{0} & \mathtt{0} & \x & \x & \x \\
    \x & \x & \x & \mathtt{1} & \mathtt{1} & \x & \x & \x \\
    \x & \x & \x & \mathtt{0} & \mathtt{0} & \x & \x & \x \\
    \x & \x & \x & \mathtt{0} & |[text=red]| \mathtt{1} & \x & \x & \x \\
    \x & \x & \x & \mathtt{1} & \mathtt{1} & \x & \x & \x \\
    \x & \x & \x & \mathtt{0} & \mathtt{0} & \x & \x & \x \\
    \x & \x & \x & \mathtt{1} & |[text=red]| \mathtt{0} & \x & \x & \x \\
    \x & \x & \x & \mathtt{1} & \mathtt{1} & \x & \x & \x \\
    \x & \x & \x & \mathtt{1} & \mathtt{1} & \x & \x & \x \\
    \x & \x & \x & \mathtt{0} & \mathtt{0} & \x & \x & \x \\
    \x & \x & \x & \mathtt{0} & \mathtt{0} & \x & \x & \x \\
    \x & \x & \x & \mathtt{1} & \mathtt{1} & \x & \x & \x \\
    \x & \x & \x & \mathtt{1} & \mathtt{1} & \x & \x & \x \\
  };
  \foreach \r in {2,5,9}
    \draw[black!60, line width=0.4pt]
      ([xshift=-2pt]m-\r-1.south west) -- ([xshift=2pt]m-\r-8.south east);
  \foreach \top/\bot/\lbl in {1/2/2, 3/5/1, 6/9/0, 10/13/{-1}}
    \node[anchor=east, font=\small]
      at ($($(m-\top-1.north west)!0.5!(m-\bot-1.south west)$) + (-14pt,0)$) {Block $\lbl$};
%  \node[font=\scriptsize, anchor=south] at ([yshift=3pt]m-1-4.north) {$t-1$};
\end{tikzpicture}
\caption{A migration from column $t-1$ to column $t$: a $\mathtt{1}$ migrates from block $0$ to
block $1$. Changed entries are shown in red.}
\label{fig:move}
\end{figure}

\medskip

\paragraph{\textbf{When $I_2$ appears}}
A copy of $I_2$ consists of columns $a < b$ and two rows, 
such that between columns $a$ and $b$ the upper row changes from $\mathtt{1}$ to $\mathtt{0}$ 
and the lower row changes from $\mathtt{0}$ to $\mathtt{1}$. 
Within a block the $\mathtt{1}$s always form a bottom segment, so the sets of $\mathtt{1}$s of a single
block in two columns are nested. Thus between columns $a$ and $b$ a block either only gains $\mathtt{1}$s or only loses them, 
so no copy of $I_2$ can have both rows in the same block.

Therefore the two rows of a copy of $I_2$ lie in distinct blocks: the lower row in some block $i$ and the upper row in some block $j > i$. Block $j$ then has fewer $\mathtt{1}$s in column $b$ than in column $a$, while block $i$ has more $\mathtt{1}$s in column $b$ than in column $a$. Conversely, suppose that between columns $a < b$ some block $j$ loses $\mathtt{1}$s while some 
lower block $i<j$ gains $\mathtt{1}$s. Then some row of block $j$  changes from $\mathtt{1}$ to $\mathtt{0}$, and some row of block $i$ changes from $\mathtt{0}$ to $\mathtt{1}$; these two rows together with columns $a$ and $b$ form a copy of $I_2$. Consequently, the matrix is $I_2$-free if and only if there are no columns $a < b$ between which some block loses $\mathtt{1}$s while a lower block gains $\mathtt{1}$s; in short,
there is \emph{no loss above a gain}.

\medskip

\paragraph{\textbf{Block sizes}}
A migration sequence specifies only how the number of $\mathtt{1}$s in each block changes, not
the numbers themselves. Block $i$ must accommodate every value its number of $\mathtt{1}$s takes,
so it needs at least as many rows as the difference between the largest and the
smallest of these values. We take exactly that many rows and let the block contain no
$\mathtt{1}$s at the moment this number is smallest. The total number of rows $N$ is then the sum
of these ranges over all blocks. The aim is therefore a long migration sequence, giving
many columns, in which the number of $\mathtt{1}$s in every block varies within a small range, giving
few rows, and which never lets a block lose $\mathtt{1}$s between two columns while a lower block gains $\mathtt{1}$s.

\medskip

\paragraph{\textbf{The token}}
It remains to decide which block a $\mathtt{1}$ migrates from at each step of the migration sequence.
This is controlled by a \emph{binary word} $w = w_1w_2\cdots w_M$ together with a \emph{token} moving on $\Z$, which we picture vertically, like the block labels. 
The token starts at $0$, and the bit $w_t$ moves it one step: up if $w_t = \mathtt{1}$ and down if $w_t = \mathtt{0}$.
If at step $t$ the token goes between positions $q$ and $q+1$, in either direction, then the $t$th migration takes a $\mathtt{1}$ from block $q$ up to block $q+1$. In this way the binary word determines the migration sequence. 
The direction of the token's step plays no role in the migration itself; it
only determines where the token is, and hence which migrations are possible next.

\medskip

\paragraph{\textbf{From the word to the matrix}}
The binary word $w$ determines a sequence of integer vectors $v(0), v(1), \dots, v(M)$, each with one entry, or coordinate, $v_i(t)$ for every integer $i$, and with only finitely many nonzero entries. We think of the entry $v_i(t)$ as belonging to block $i$. Writing $e_i$ for the $i$-th unit vector, we start with $v(0)=e_0$, and if step $t$ moves the token between positions $q$ and $q+1$, we set
\[v(t)=v(t-1)+e_{q+1}-e_q .\]
So each step lowers the entry of block $q$ by one and raises the entry of block $q+1$ by one, just as a $\mathtt{1}$ migrates from block $q$ to block $q+1$.

In turn, these vectors determine the matrix. Let $\ov_i=\max_t v_i(t)$ and $\uv_i=\min_t v_i(t)$.
Block $i$ gets $\ov_i-\uv_i$ rows, so the matrix has $N=\sum_i(\ov_i-\uv_i)$ rows in total. 
In column $t$, the $\mathtt{1}$s of block $i$ fill its bottom rows, and 
\begin{equation}\label{eq:ones-count}
\#\{\text{$\mathtt{1}$s of block $i$ in column $t$}\} = v_i(t)-\uv_i .
\end{equation}
We call this matrix the \emph{block matrix} of the word $w$ and denote it by $A(w)$. 
The entries of $v(t)$ may be negative; only their changes matter.
Hence, by the criterion above, 
$A(w)$ is $I_2$-free if and only if there are no columns $a < b$ and
indices $i < j$ with
\begin{equation}\label{eq:I2}
  v_i(a)<v_i(b)\qquad\text{and}\qquad v_j(a)>v_j(b).
\end{equation}

Furthermore, $v(t)$ encodes the position of the token. Initially the only odd entry of $v(0) =e_0$ is at $0$, the
token's position. A step from position $p$ changes $v_p$ and the entry at the token's new position
by one each, so afterwards the only odd entry is again at the token's position.
Thus $v(t)$ can be computed from $v(t-1)$ and $w_t$ alone: if $p$ is the position of the odd entry of $v(t-1)$, then $w_t = \mathtt{1}$ adds $e_{p+1}-e_p$, and $w_t = \mathtt{0}$ adds $e_p-e_{p-1}$. 

\medskip

\paragraph{\textbf{Example}}
The word $w=\mathtt{0101101100}$ moves the token through the positions
\[
  0,\,-1,\,0,\,-1,\,0,\,1,\,0,\,1,\,2,\,1,\,0 .
\]
Only the entries $v_2,v_1,v_0,v_{-1}$ of the vectors $v(t)$ are ever nonzero.
We list them with the largest index on top, so that each row lines up with the
corresponding block of the matrix below:
\[
\begin{array}{r|rrrrrrrrrrr}
t&0&1&2&3&4&5&6&7&8&9&10\\\hline
v_{2}&0&0&0&0&0&0&0&0&\tok{1}&2&2\\
v_{1}&0&0&0&0&0&\tok{1}&2&\tok{3}&2&\tok{1}&2\\
v_{0}&\tok{1}&2&\tok{3}&4&\tok{5}&4&\tok{3}&2&2&2&\tok{1}\\
v_{-1}&0&\tok{-1}&-2&\tok{-3}&-4&-4&-4&-4&-4&-4&-4
\end{array}
\]
In each column the circled entry is the odd one, and its row is the token's position.
The extremes are $\ov_2=2$, $\ov_1=3$, $\ov_0=5$, $\ov_{-1}=0$ and
$\uv_2=0$, $\uv_1=0$, $\uv_0=1$, $\uv_{-1}=-4$, so blocks $2,1,0,-1$ have
$2,3,4,4$ rows and $N=13$. Stacking block $2$ on top and block $-1$ at the bottom,
and filling the blocks according to \eqref{eq:ones-count},
gives the block matrix $A(w)$:
\begin{center}
\begin{tikzpicture}
  \matrix (m) [
    matrix of math nodes,
    nodes={minimum width=1.2em, minimum height=1.1em, inner sep=1pt, anchor=center},
    column sep=0.15em, row sep=0.05em,
    left delimiter=(, right delimiter=)
  ] {
    \mathtt{0} & \mathtt{0} & \mathtt{0} & \mathtt{0} & \mathtt{0} & \mathtt{0} & \mathtt{0} & \mathtt{0} & \mathtt{0} & \mathtt{1} & \mathtt{1} \\
    \mathtt{0} & \mathtt{0} & \mathtt{0} & \mathtt{0} & \mathtt{0} & \mathtt{0} & \mathtt{0} & \mathtt{0} & \mathtt{1} & \mathtt{1} & \mathtt{1} \\
    \mathtt{0} & \mathtt{0} & \mathtt{0} & \mathtt{0} & \mathtt{0} & \mathtt{0} & \mathtt{0} & \mathtt{1} & \mathtt{0} & \mathtt{0} & \mathtt{0} \\
    \mathtt{0} & \mathtt{0} & \mathtt{0} & \mathtt{0} & \mathtt{0} & \mathtt{0} & \mathtt{1} & \mathtt{1} & \mathtt{1} & \mathtt{0} & \mathtt{1} \\
    \mathtt{0} & \mathtt{0} & \mathtt{0} & \mathtt{0} & \mathtt{0} & \mathtt{1} & \mathtt{1} & \mathtt{1} & \mathtt{1} & \mathtt{1} & \mathtt{1} \\
    \mathtt{0} & \mathtt{0} & \mathtt{0} & \mathtt{0} & \mathtt{1} & \mathtt{0} & \mathtt{0} & \mathtt{0} & \mathtt{0} & \mathtt{0} & \mathtt{0} \\
    \mathtt{0} & \mathtt{0} & \mathtt{0} & \mathtt{1} & \mathtt{1} & \mathtt{1} & \mathtt{0} & \mathtt{0} & \mathtt{0} & \mathtt{0} & \mathtt{0} \\
    \mathtt{0} & \mathtt{0} & \mathtt{1} & \mathtt{1} & \mathtt{1} & \mathtt{1} & \mathtt{1} & \mathtt{0} & \mathtt{0} & \mathtt{0} & \mathtt{0} \\
    \mathtt{0} & \mathtt{1} & \mathtt{1} & \mathtt{1} & \mathtt{1} & \mathtt{1} & \mathtt{1} & \mathtt{1} & \mathtt{1} & \mathtt{1} & \mathtt{0} \\
    \mathtt{1} & \mathtt{0} & \mathtt{0} & \mathtt{0} & \mathtt{0} & \mathtt{0} & \mathtt{0} & \mathtt{0} & \mathtt{0} & \mathtt{0} & \mathtt{0} \\
    \mathtt{1} & \mathtt{1} & \mathtt{0} & \mathtt{0} & \mathtt{0} & \mathtt{0} & \mathtt{0} & \mathtt{0} & \mathtt{0} & \mathtt{0} & \mathtt{0} \\
    \mathtt{1} & \mathtt{1} & \mathtt{1} & \mathtt{0} & \mathtt{0} & \mathtt{0} & \mathtt{0} & \mathtt{0} & \mathtt{0} & \mathtt{0} & \mathtt{0} \\
    \mathtt{1} & \mathtt{1} & \mathtt{1} & \mathtt{1} & \mathtt{0} & \mathtt{0} & \mathtt{0} & \mathtt{0} & \mathtt{0} & \mathtt{0} & \mathtt{0} \\
  };
  \foreach \r in {2,5,9}
    \draw[black!60, line width=0.4pt]
      ([xshift=-2pt]m-\r-1.south west) -- ([xshift=2pt]m-\r-11.south east);
  \foreach \top/\bot/\lbl in {1/2/2, 3/5/1, 6/9/0, 10/13/{-1}}
    \node[anchor=east, font=\small]
      at ($($(m-\top-1.north west)!0.5!(m-\bot-1.south west)$) + (-14pt,0)$) {Block $\lbl$};
  \foreach \c [evaluate=\c as \t using int(\c-1)] in {1,...,11}
    \node[font=\scriptsize, anchor=south] at ([yshift=3pt]m-1-\c.north) {$\t$};
\end{tikzpicture}
\end{center}
By \eqref{eq:ones-count}, the numbers of $\mathtt{1}$s in column $0$ are $0,0,0,4$ in blocks
$2,1,0,-1$: the higher blocks contain no $\mathtt{1}$s and all four rows of block $-1$
contain $\mathtt{1}$s. From there, the four $\mathtt{1}$s migrate upward block by block.
For instance, from column $4$ to column $5$ the token moves from $0$ to $1$: $v_0$ drops
from $5$ to $4$ and $v_1$ rises from $0$ to $1$, so the top $\mathtt{1}$ of block $0$ becomes
a $\mathtt{0}$ and the bottom $\mathtt{0}$ of block $1$ becomes a $\mathtt{1}$. In the last step the token moves
back from $1$ to $0$, yet a $\mathtt{1}$ still migrates up, from block $0$ to block $1$.
Every column has four $\mathtt{1}$s and nine $\mathtt{0}$s; appending five constant rows of $\mathtt{1}$s gives
a balanced $I_2$-free $18\times 11$ matrix.

\medskip

\paragraph{\textbf{The recursive word}}
We now define the specific binary words whose block matrices prove
Theorem~\ref{thm:matrix}. Let
\[
  S=\mathtt{0101}\,\mathtt{101}\,(\mathtt{1001})^3\,\mathtt{101}\,\mathtt{1010} ,
\]
where exponents denote repetition, so that $S$ has length $4+3+(4\cdot 3)+3+4=26$.
Start with $B_0=\mathtt{1}$, and obtain $B_{k+1}$ from $B_k$ by replacing every $\mathtt{1}$ with $S$
and every $\mathtt{0}$ with $\bar S$, the word obtained from $S$ by interchanging $\mathtt{0}$s and
$\mathtt{1}$s. Thus $B_k$ has length $26^k$. 

\begin{theorem}\label{thm:blocks}
For every $k\ge1$, the block matrix $A(B_k)$ is $I_2$-free. Moreover, in each column
the number of $\mathtt{1}$s is at most $9\cdot13^{k-1}$ and the number of $\mathtt{0}$s is at most
$23\cdot13^{k-1}$.
\end{theorem}

We prove Theorem~\ref{thm:blocks} in the following section. First we show that it
implies Theorem~\ref{thm:matrix}.

\begin{proof}[Proof of Theorem~\ref{thm:matrix}]
The word $B_k$ has length $26^k$, so $A(B_k)$ has $26^k+1$ distinct columns, all with
the same number of $\mathtt{1}$s. Constant rows cannot take part in a copy of $I_2$. By
Theorem~\ref{thm:blocks}, in each column of $A(B_k)$ both the number of $\mathtt{1}$s and the
number of $\mathtt{0}$s are at most $23\cdot13^{k-1}$. Hence, for every even
$n\ge 46\cdot13^{k-1}$, appending constant rows of $\mathtt{1}$s and of $\mathtt{0}$s until each column
has $n/2$ of each gives a balanced $I_2$-free matrix with $n$ rows and $26^k+1$
columns.

Recall that $\gamma=\log 26/\log 13$, so that $(13^k)^\gamma=26^k$. Given $n\ge 46$,
take the largest $k\ge1$ with $46\cdot13^{k-1}\le n$. Then $n<46\cdot13^{k}$, so
$(n/46)^\gamma<26^k$, and the matrix above has more than $1+(n/46)^\gamma$ columns.
For even $n<46$ we have $(n/46)^\gamma<1$, so two columns suffice. These are provided
by the word $B_0=\mathtt{1}$, whose single migration takes a $\mathtt{1}$ from block $0$ to block $1$.
Its block matrix is the $2\times2$ anti-identity, which is $I_2$-free, padded with constant rows as before.
\end{proof}
%==============================================================================
\section{Proof of Theorem~\ref{thm:blocks}}\label{sec:proof}
%==============================================================================

Throughout, $p(t)$ denotes the token's position after $t$ steps, that is, the unique
odd coordinate of $v(t)$. For integer vectors $A\le B$ (coordinatewise) we write
$[A,B]$ for the box of all integer vectors between them; its \emph{projection} at
$i$ is the interval $[A_i,B_i]$.

So far, every run of a word started at $v(0)=e_0$ and produced the sequence
$v(0),v(1),\dots,v(M)$ of Section~\ref{sec:construction}.
%; from now on we denote it
%by $v^{\circ}(0),\dots,v^{\circ}(M)$. 
Nothing depends on this choice of
starting vector. Let $u$ be any vector with a single odd coordinate, set
$v'(0)=u$, and apply the same update rule. Then $u-e_{p(0)}$ is even, and
\[
  v'(t)=\sigma\bigl(v(t)\bigr)+\bigl(u-e_{p(0)}\bigr),
\]
where $\sigma$ shifts all indices by $p(0)$. Shifting indices only relabels the
blocks, keeping their order, and adding a fixed vector to every $v(t)$ changes
neither the differences $v_i(t)-\uv_i$ nor the block sizes $\ov_i-\uv_i$. Hence the
block matrix is the same. Since the added vector is even, parities are preserved,
and all notions introduced below remain unchanged as well. 
So from this point, $v(0)$ can be taken to be any vector with a single odd coordinate.

\subsection{Squares and robustness}

For a step $t$, let $Q(t)=[L(t),U(t)]$ be the smallest box with 
$L(t)$ and $U(t)$ even that contains $v(t-1)$ and $v(t)$. 
This is a square of side length two. 
Indeed, the step changes exactly two coordinates, the token's old and new positions. 
At each of them the two values differ by one and exactly one of them is odd,
so the projection is the interval of length two centered at the odd value. 
Every other coordinate is fixed and even, so its projection is a
single point. Explicitly, with $v=v(t-1)$ and $p=p(t-1)$,
\[
  Q(t)=\begin{cases}
    [\,v-e_p,\ v+e_p+2e_{p+1}\,] & \text{if } w_t = \mathtt{1},\\[2pt]
    [\,v-e_p-2e_{p-1},\ v+e_p\,] & \text{if } w_t = \mathtt{0}.
  \end{cases}
\]

For steps $t<t'$, we say that a \emph{gain is possible} at $i$ if 
$U_i(t') > L_i(t)$, that is, 
\emph{some} vector of $Q(t')$ has a larger $i$th coordinate than 
\emph{some} vector of $Q(t)$. 
Similarly, a \emph{loss is possible} at $j$ if $L_j(t') < U_j(t)$. 
Recall from~\eqref{eq:I2} that $A(w)$ is $I_2$-free exactly when there is ``no loss above a gain''. We call a word, or any sequence of steps, \emph{robust} if no two of its squares allow a loss above a gain:
\begin{equation}\label{eq:robust}
  U_i(t')>L_i(t) \quad\text{and}\quad L_j(t')<U_j(t)
  \qquad\Longrightarrow\qquad i\ge j .
\end{equation}
A gain at $i$ and a loss at $j\ne i$ can be tested separately, because a square is a product of intervals. 
So~\eqref{eq:robust} says that no choice of a vector in $Q(t)$ and a vector in $Q(t')$ satisfies the inequalities in~\eqref{eq:I2}. In this sense the block matrix of a robust word is robustly $I_2$-free: the criterion survives when the vectors are replaced by arbitrary points of the squares. 

\begin{lemma}\label{lem:robust}
If a word $w$ is robust, then $A(w)$ is $I_2$-free.
\end{lemma}

\begin{proof}
Suppose that $A(w)$ contains a copy of $I_2$, that is, there are 
columns $a < b$ and indices $i < j$ satisfying~\eqref{eq:I2}, so that  
between $a$ and $b$ there is a loss at $j$ above a gain at $i$. 
If $b=a+1$, the two columns differ by a single step, between $q$ and $q+1$ say.
Then $v(b)-v(a)=e_{q+1}-e_q$, so the only loss, at $q$, lies below the only gain, at $q+1$, a contradiction.
If $b\ge a+2$, then $v(a)\in Q(a+1)$ and $v(b)\in Q(b)$ with $a+1<b$.
So between these two squares a gain is possible at $i$ and a loss at $j>i$,
contradicting~\eqref{eq:robust}.
\end{proof}

By Lemma~\ref{lem:robust}, it remains to show that every $B_k$ is robust. Our plan for the rest of this section is to prove this by induction on $k$. The base case is immediate: the word $B_0=\mathtt{1}$ has just one square, so it is robust.

\subsection{What substitution does to one step}
Define the linear map $T$ on finitely supported integer vectors by
\[
  Te_p=4e_{2p-1}+5e_{2p}+4e_{2p+1}.
\]
It has nonnegative entries and column sums $13$. 
Observe that $(Tv)_{2m}=5v_m$ is odd if and only if $v_m$ is odd, 
while $(Tv)_{2m+1}=4(v_m+v_{m+1})$ is always even. 
Hence, if the token of $v$ is at $p$, then the token of $Tv$ is at $2p$. 
In the induction step, whenever $B_k$ is run from a vector $v$ with a single odd coordinate, 
we run $B_{k+1}$ from $Tv$. 
Since $Tv$ again has a single odd coordinate, this does not change the block matrix of $B_{k+1}$, 
by the discussion at the beginning of this section. 

Steps of $B_k$ are called \emph{coarse}, and steps of $B_{k+1}$ are called \emph{fine}; we use the same words for their vectors, squares, indices, and tokens. Each coarse step is replaced by $26$ fine steps, whose bits form $S$ or $\bar S$. We call these $26$ fine steps the \emph{segment} of the coarse step.

\begin{lemma}\label{lem:subst}
Consider a coarse step $t$, from $v(t-1)$ to $v(t)$, and run its segment
starting at $Tv(t-1)$.
\begin{enumerate}
  \item[(i)] The segment ends at $Tv(t)$.
  \item[(ii)] All squares of the segment lie in $[TL(t),TU(t)]$.
  \item[(iii)] Suppose $w_t = \mathtt{1}$ and the coarse token is at $p = p(t-1)$. 
  Then the segment changes only the fine coordinates $2p+c$ with $-1 \leq c \leq 3$. 
  Measured from $Tv(t-1)$, these coordinates and the extremes of the corners over all squares of the segment are:
\begin{equation}\label{eq:template}
\begin{array}{l|rrrrr}
  c & -1 & 0 & 1 & 2 & 3\\ \hline
  \textup{start} & 0 & 0 & 0 & 0 & 0\\
  \textup{end} & -4 & -5 & 0 & 5 & 4\\
  \textup{min lower} & -4 & -5 & 0 & 0 & 0\\
  \textup{max upper} & 0 & 5 & 4 & 10 & 4
\end{array}
\end{equation}
\end{enumerate}
\end{lemma}

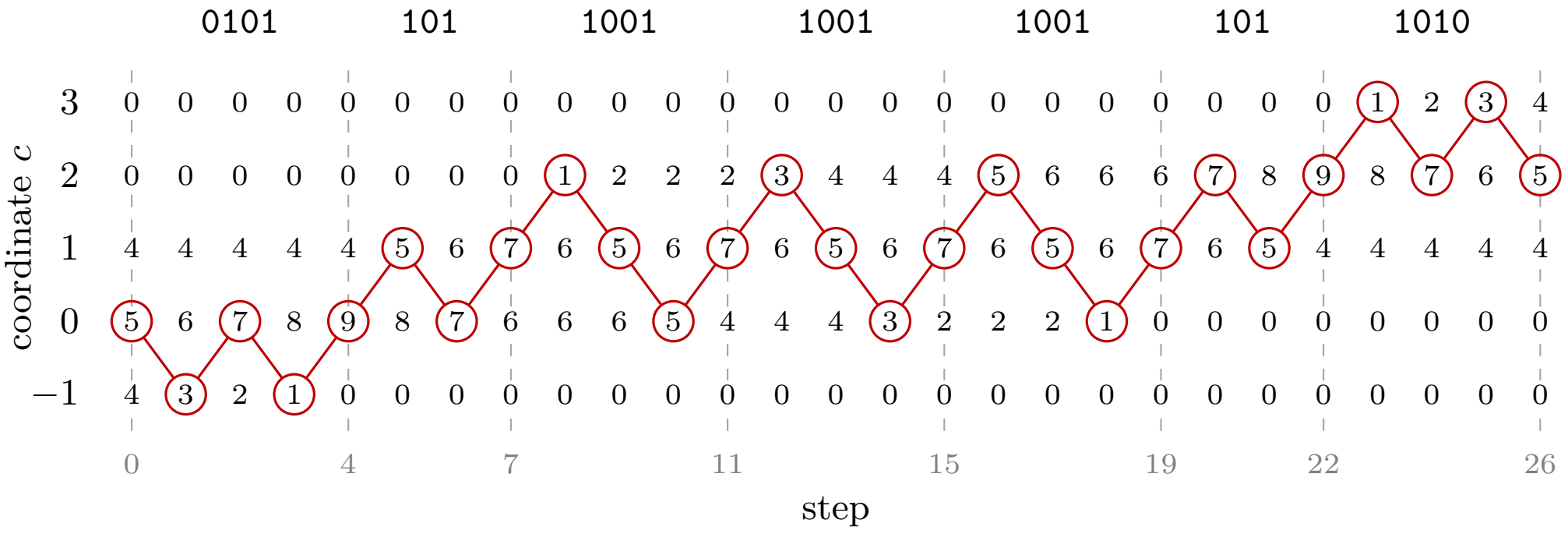
\begin{figure}[ht]
\centering
\begin{tikzpicture}[x=0.46cm,y=0.62cm]
\node[left,font=\small] at (-0.7,-1) {$-1$};
\node[left,font=\small] at (-0.7,0) {$0$};
\node[left,font=\small] at (-0.7,1) {$1$};
\node[left,font=\small] at (-0.7,2) {$2$};
\node[left,font=\small] at (-0.7,3) {$3$};
\draw[gray!70,dashed] (0,-1.5) -- (0,3.6);
\draw[gray!70,dashed] (4,-1.5) -- (4,3.6);
\draw[gray!70,dashed] (7,-1.5) -- (7,3.6);
\draw[gray!70,dashed] (11,-1.5) -- (11,3.6);
\draw[gray!70,dashed] (15,-1.5) -- (15,3.6);
\draw[gray!70,dashed] (19,-1.5) -- (19,3.6);
\draw[gray!70,dashed] (22,-1.5) -- (22,3.6);
\draw[gray!70,dashed] (26,-1.5) -- (26,3.6);
\node[font=\small\ttfamily] at (2.0,4.1) {0101};
\node[font=\small\ttfamily] at (5.5,4.1) {101};
\node[font=\small\ttfamily] at (9.0,4.1) {1001};
\node[font=\small\ttfamily] at (13.0,4.1) {1001};
\node[font=\small\ttfamily] at (17.0,4.1) {1001};
\node[font=\small\ttfamily] at (20.5,4.1) {101};
\node[font=\small\ttfamily] at (24.0,4.1) {1010};
\draw[red!75!black,line width=0.6pt,shorten <=0.17cm,shorten >=0.17cm] (0,0) -- (1,-1);
\draw[red!75!black,line width=0.6pt,shorten <=0.17cm,shorten >=0.17cm] (1,-1) -- (2,0);
\draw[red!75!black,line width=0.6pt,shorten <=0.17cm,shorten >=0.17cm] (2,0) -- (3,-1);
\draw[red!75!black,line width=0.6pt,shorten <=0.17cm,shorten >=0.17cm] (3,-1) -- (4,0);
\draw[red!75!black,line width=0.6pt,shorten <=0.17cm,shorten >=0.17cm] (4,0) -- (5,1);
\draw[red!75!black,line width=0.6pt,shorten <=0.17cm,shorten >=0.17cm] (5,1) -- (6,0);
\draw[red!75!black,line width=0.6pt,shorten <=0.17cm,shorten >=0.17cm] (6,0) -- (7,1);
\draw[red!75!black,line width=0.6pt,shorten <=0.17cm,shorten >=0.17cm] (7,1) -- (8,2);
\draw[red!75!black,line width=0.6pt,shorten <=0.17cm,shorten >=0.17cm] (8,2) -- (9,1);
\draw[red!75!black,line width=0.6pt,shorten <=0.17cm,shorten >=0.17cm] (9,1) -- (10,0);
\draw[red!75!black,line width=0.6pt,shorten <=0.17cm,shorten >=0.17cm] (10,0) -- (11,1);
\draw[red!75!black,line width=0.6pt,shorten <=0.17cm,shorten >=0.17cm] (11,1) -- (12,2);
\draw[red!75!black,line width=0.6pt,shorten <=0.17cm,shorten >=0.17cm] (12,2) -- (13,1);
\draw[red!75!black,line width=0.6pt,shorten <=0.17cm,shorten >=0.17cm] (13,1) -- (14,0);
\draw[red!75!black,line width=0.6pt,shorten <=0.17cm,shorten >=0.17cm] (14,0) -- (15,1);
\draw[red!75!black,line width=0.6pt,shorten <=0.17cm,shorten >=0.17cm] (15,1) -- (16,2);
\draw[red!75!black,line width=0.6pt,shorten <=0.17cm,shorten >=0.17cm] (16,2) -- (17,1);
\draw[red!75!black,line width=0.6pt,shorten <=0.17cm,shorten >=0.17cm] (17,1) -- (18,0);
\draw[red!75!black,line width=0.6pt,shorten <=0.17cm,shorten >=0.17cm] (18,0) -- (19,1);
\draw[red!75!black,line width=0.6pt,shorten <=0.17cm,shorten >=0.17cm] (19,1) -- (20,2);
\draw[red!75!black,line width=0.6pt,shorten <=0.17cm,shorten >=0.17cm] (20,2) -- (21,1);
\draw[red!75!black,line width=0.6pt,shorten <=0.17cm,shorten >=0.17cm] (21,1) -- (22,2);
\draw[red!75!black,line width=0.6pt,shorten <=0.17cm,shorten >=0.17cm] (22,2) -- (23,3);
\draw[red!75!black,line width=0.6pt,shorten <=0.17cm,shorten >=0.17cm] (23,3) -- (24,2);
\draw[red!75!black,line width=0.6pt,shorten <=0.17cm,shorten >=0.17cm] (24,2) -- (25,3);
\draw[red!75!black,line width=0.6pt,shorten <=0.17cm,shorten >=0.17cm] (25,3) -- (26,2);
\node[font=\scriptsize,fill=white,inner sep=1pt] at (0,-1) {$4$};
\node[font=\scriptsize,fill=white,inner sep=1pt] at (0,0) {$5$};
\node[font=\scriptsize,fill=white,inner sep=1pt] at (0,1) {$4$};
\node[font=\scriptsize,fill=white,inner sep=1pt] at (0,2) {$0$};
\node[font=\scriptsize,fill=white,inner sep=1pt] at (0,3) {$0$};
\draw[red!75!black,line width=0.6pt] (0,0) circle (0.17cm);
\node[font=\scriptsize,fill=white,inner sep=1pt] at (1,-1) {$3$};
\node[font=\scriptsize,fill=white,inner sep=1pt] at (1,0) {$6$};
\node[font=\scriptsize,fill=white,inner sep=1pt] at (1,1) {$4$};
\node[font=\scriptsize,fill=white,inner sep=1pt] at (1,2) {$0$};
\node[font=\scriptsize,fill=white,inner sep=1pt] at (1,3) {$0$};
\draw[red!75!black,line width=0.6pt] (1,-1) circle (0.17cm);
\node[font=\scriptsize,fill=white,inner sep=1pt] at (2,-1) {$2$};
\node[font=\scriptsize,fill=white,inner sep=1pt] at (2,0) {$7$};
\node[font=\scriptsize,fill=white,inner sep=1pt] at (2,1) {$4$};
\node[font=\scriptsize,fill=white,inner sep=1pt] at (2,2) {$0$};
\node[font=\scriptsize,fill=white,inner sep=1pt] at (2,3) {$0$};
\draw[red!75!black,line width=0.6pt] (2,0) circle (0.17cm);
\node[font=\scriptsize,fill=white,inner sep=1pt] at (3,-1) {$1$};
\node[font=\scriptsize,fill=white,inner sep=1pt] at (3,0) {$8$};
\node[font=\scriptsize,fill=white,inner sep=1pt] at (3,1) {$4$};
\node[font=\scriptsize,fill=white,inner sep=1pt] at (3,2) {$0$};
\node[font=\scriptsize,fill=white,inner sep=1pt] at (3,3) {$0$};
\draw[red!75!black,line width=0.6pt] (3,-1) circle (0.17cm);
\node[font=\scriptsize,fill=white,inner sep=1pt] at (4,-1) {$0$};
\node[font=\scriptsize,fill=white,inner sep=1pt] at (4,0) {$9$};
\node[font=\scriptsize,fill=white,inner sep=1pt] at (4,1) {$4$};
\node[font=\scriptsize,fill=white,inner sep=1pt] at (4,2) {$0$};
\node[font=\scriptsize,fill=white,inner sep=1pt] at (4,3) {$0$};
\draw[red!75!black,line width=0.6pt] (4,0) circle (0.17cm);
\node[font=\scriptsize,fill=white,inner sep=1pt] at (5,-1) {$0$};
\node[font=\scriptsize,fill=white,inner sep=1pt] at (5,0) {$8$};
\node[font=\scriptsize,fill=white,inner sep=1pt] at (5,1) {$5$};
\node[font=\scriptsize,fill=white,inner sep=1pt] at (5,2) {$0$};
\node[font=\scriptsize,fill=white,inner sep=1pt] at (5,3) {$0$};
\draw[red!75!black,line width=0.6pt] (5,1) circle (0.17cm);
\node[font=\scriptsize,fill=white,inner sep=1pt] at (6,-1) {$0$};
\node[font=\scriptsize,fill=white,inner sep=1pt] at (6,0) {$7$};
\node[font=\scriptsize,fill=white,inner sep=1pt] at (6,1) {$6$};
\node[font=\scriptsize,fill=white,inner sep=1pt] at (6,2) {$0$};
\node[font=\scriptsize,fill=white,inner sep=1pt] at (6,3) {$0$};
\draw[red!75!black,line width=0.6pt] (6,0) circle (0.17cm);
\node[font=\scriptsize,fill=white,inner sep=1pt] at (7,-1) {$0$};
\node[font=\scriptsize,fill=white,inner sep=1pt] at (7,0) {$6$};
\node[font=\scriptsize,fill=white,inner sep=1pt] at (7,1) {$7$};
\node[font=\scriptsize,fill=white,inner sep=1pt] at (7,2) {$0$};
\node[font=\scriptsize,fill=white,inner sep=1pt] at (7,3) {$0$};
\draw[red!75!black,line width=0.6pt] (7,1) circle (0.17cm);
\node[font=\scriptsize,fill=white,inner sep=1pt] at (8,-1) {$0$};
\node[font=\scriptsize,fill=white,inner sep=1pt] at (8,0) {$6$};
\node[font=\scriptsize,fill=white,inner sep=1pt] at (8,1) {$6$};
\node[font=\scriptsize,fill=white,inner sep=1pt] at (8,2) {$1$};
\node[font=\scriptsize,fill=white,inner sep=1pt] at (8,3) {$0$};
\draw[red!75!black,line width=0.6pt] (8,2) circle (0.17cm);
\node[font=\scriptsize,fill=white,inner sep=1pt] at (9,-1) {$0$};
\node[font=\scriptsize,fill=white,inner sep=1pt] at (9,0) {$6$};
\node[font=\scriptsize,fill=white,inner sep=1pt] at (9,1) {$5$};
\node[font=\scriptsize,fill=white,inner sep=1pt] at (9,2) {$2$};
\node[font=\scriptsize,fill=white,inner sep=1pt] at (9,3) {$0$};
\draw[red!75!black,line width=0.6pt] (9,1) circle (0.17cm);
\node[font=\scriptsize,fill=white,inner sep=1pt] at (10,-1) {$0$};
\node[font=\scriptsize,fill=white,inner sep=1pt] at (10,0) {$5$};
\node[font=\scriptsize,fill=white,inner sep=1pt] at (10,1) {$6$};
\node[font=\scriptsize,fill=white,inner sep=1pt] at (10,2) {$2$};
\node[font=\scriptsize,fill=white,inner sep=1pt] at (10,3) {$0$};
\draw[red!75!black,line width=0.6pt] (10,0) circle (0.17cm);
\node[font=\scriptsize,fill=white,inner sep=1pt] at (11,-1) {$0$};
\node[font=\scriptsize,fill=white,inner sep=1pt] at (11,0) {$4$};
\node[font=\scriptsize,fill=white,inner sep=1pt] at (11,1) {$7$};
\node[font=\scriptsize,fill=white,inner sep=1pt] at (11,2) {$2$};
\node[font=\scriptsize,fill=white,inner sep=1pt] at (11,3) {$0$};
\draw[red!75!black,line width=0.6pt] (11,1) circle (0.17cm);
\node[font=\scriptsize,fill=white,inner sep=1pt] at (12,-1) {$0$};
\node[font=\scriptsize,fill=white,inner sep=1pt] at (12,0) {$4$};
\node[font=\scriptsize,fill=white,inner sep=1pt] at (12,1) {$6$};
\node[font=\scriptsize,fill=white,inner sep=1pt] at (12,2) {$3$};
\node[font=\scriptsize,fill=white,inner sep=1pt] at (12,3) {$0$};
\draw[red!75!black,line width=0.6pt] (12,2) circle (0.17cm);
\node[font=\scriptsize,fill=white,inner sep=1pt] at (13,-1) {$0$};
\node[font=\scriptsize,fill=white,inner sep=1pt] at (13,0) {$4$};
\node[font=\scriptsize,fill=white,inner sep=1pt] at (13,1) {$5$};
\node[font=\scriptsize,fill=white,inner sep=1pt] at (13,2) {$4$};
\node[font=\scriptsize,fill=white,inner sep=1pt] at (13,3) {$0$};
\draw[red!75!black,line width=0.6pt] (13,1) circle (0.17cm);
\node[font=\scriptsize,fill=white,inner sep=1pt] at (14,-1) {$0$};
\node[font=\scriptsize,fill=white,inner sep=1pt] at (14,0) {$3$};
\node[font=\scriptsize,fill=white,inner sep=1pt] at (14,1) {$6$};
\node[font=\scriptsize,fill=white,inner sep=1pt] at (14,2) {$4$};
\node[font=\scriptsize,fill=white,inner sep=1pt] at (14,3) {$0$};
\draw[red!75!black,line width=0.6pt] (14,0) circle (0.17cm);
\node[font=\scriptsize,fill=white,inner sep=1pt] at (15,-1) {$0$};
\node[font=\scriptsize,fill=white,inner sep=1pt] at (15,0) {$2$};
\node[font=\scriptsize,fill=white,inner sep=1pt] at (15,1) {$7$};
\node[font=\scriptsize,fill=white,inner sep=1pt] at (15,2) {$4$};
\node[font=\scriptsize,fill=white,inner sep=1pt] at (15,3) {$0$};
\draw[red!75!black,line width=0.6pt] (15,1) circle (0.17cm);
\node[font=\scriptsize,fill=white,inner sep=1pt] at (16,-1) {$0$};
\node[font=\scriptsize,fill=white,inner sep=1pt] at (16,0) {$2$};
\node[font=\scriptsize,fill=white,inner sep=1pt] at (16,1) {$6$};
\node[font=\scriptsize,fill=white,inner sep=1pt] at (16,2) {$5$};
\node[font=\scriptsize,fill=white,inner sep=1pt] at (16,3) {$0$};
\draw[red!75!black,line width=0.6pt] (16,2) circle (0.17cm);
\node[font=\scriptsize,fill=white,inner sep=1pt] at (17,-1) {$0$};
\node[font=\scriptsize,fill=white,inner sep=1pt] at (17,0) {$2$};
\node[font=\scriptsize,fill=white,inner sep=1pt] at (17,1) {$5$};
\node[font=\scriptsize,fill=white,inner sep=1pt] at (17,2) {$6$};
\node[font=\scriptsize,fill=white,inner sep=1pt] at (17,3) {$0$};
\draw[red!75!black,line width=0.6pt] (17,1) circle (0.17cm);
\node[font=\scriptsize,fill=white,inner sep=1pt] at (18,-1) {$0$};
\node[font=\scriptsize,fill=white,inner sep=1pt] at (18,0) {$1$};
\node[font=\scriptsize,fill=white,inner sep=1pt] at (18,1) {$6$};
\node[font=\scriptsize,fill=white,inner sep=1pt] at (18,2) {$6$};
\node[font=\scriptsize,fill=white,inner sep=1pt] at (18,3) {$0$};
\draw[red!75!black,line width=0.6pt] (18,0) circle (0.17cm);
\node[font=\scriptsize,fill=white,inner sep=1pt] at (19,-1) {$0$};
\node[font=\scriptsize,fill=white,inner sep=1pt] at (19,0) {$0$};
\node[font=\scriptsize,fill=white,inner sep=1pt] at (19,1) {$7$};
\node[font=\scriptsize,fill=white,inner sep=1pt] at (19,2) {$6$};
\node[font=\scriptsize,fill=white,inner sep=1pt] at (19,3) {$0$};
\draw[red!75!black,line width=0.6pt] (19,1) circle (0.17cm);
\node[font=\scriptsize,fill=white,inner sep=1pt] at (20,-1) {$0$};
\node[font=\scriptsize,fill=white,inner sep=1pt] at (20,0) {$0$};
\node[font=\scriptsize,fill=white,inner sep=1pt] at (20,1) {$6$};
\node[font=\scriptsize,fill=white,inner sep=1pt] at (20,2) {$7$};
\node[font=\scriptsize,fill=white,inner sep=1pt] at (20,3) {$0$};
\draw[red!75!black,line width=0.6pt] (20,2) circle (0.17cm);
\node[font=\scriptsize,fill=white,inner sep=1pt] at (21,-1) {$0$};
\node[font=\scriptsize,fill=white,inner sep=1pt] at (21,0) {$0$};
\node[font=\scriptsize,fill=white,inner sep=1pt] at (21,1) {$5$};
\node[font=\scriptsize,fill=white,inner sep=1pt] at (21,2) {$8$};
\node[font=\scriptsize,fill=white,inner sep=1pt] at (21,3) {$0$};
\draw[red!75!black,line width=0.6pt] (21,1) circle (0.17cm);
\node[font=\scriptsize,fill=white,inner sep=1pt] at (22,-1) {$0$};
\node[font=\scriptsize,fill=white,inner sep=1pt] at (22,0) {$0$};
\node[font=\scriptsize,fill=white,inner sep=1pt] at (22,1) {$4$};
\node[font=\scriptsize,fill=white,inner sep=1pt] at (22,2) {$9$};
\node[font=\scriptsize,fill=white,inner sep=1pt] at (22,3) {$0$};
\draw[red!75!black,line width=0.6pt] (22,2) circle (0.17cm);
\node[font=\scriptsize,fill=white,inner sep=1pt] at (23,-1) {$0$};
\node[font=\scriptsize,fill=white,inner sep=1pt] at (23,0) {$0$};
\node[font=\scriptsize,fill=white,inner sep=1pt] at (23,1) {$4$};
\node[font=\scriptsize,fill=white,inner sep=1pt] at (23,2) {$8$};
\node[font=\scriptsize,fill=white,inner sep=1pt] at (23,3) {$1$};
\draw[red!75!black,line width=0.6pt] (23,3) circle (0.17cm);
\node[font=\scriptsize,fill=white,inner sep=1pt] at (24,-1) {$0$};
\node[font=\scriptsize,fill=white,inner sep=1pt] at (24,0) {$0$};
\node[font=\scriptsize,fill=white,inner sep=1pt] at (24,1) {$4$};
\node[font=\scriptsize,fill=white,inner sep=1pt] at (24,2) {$7$};
\node[font=\scriptsize,fill=white,inner sep=1pt] at (24,3) {$2$};
\draw[red!75!black,line width=0.6pt] (24,2) circle (0.17cm);
\node[font=\scriptsize,fill=white,inner sep=1pt] at (25,-1) {$0$};
\node[font=\scriptsize,fill=white,inner sep=1pt] at (25,0) {$0$};
\node[font=\scriptsize,fill=white,inner sep=1pt] at (25,1) {$4$};
\node[font=\scriptsize,fill=white,inner sep=1pt] at (25,2) {$6$};
\node[font=\scriptsize,fill=white,inner sep=1pt] at (25,3) {$3$};
\draw[red!75!black,line width=0.6pt] (25,3) circle (0.17cm);
\node[font=\scriptsize,fill=white,inner sep=1pt] at (26,-1) {$0$};
\node[font=\scriptsize,fill=white,inner sep=1pt] at (26,0) {$0$};
\node[font=\scriptsize,fill=white,inner sep=1pt] at (26,1) {$4$};
\node[font=\scriptsize,fill=white,inner sep=1pt] at (26,2) {$5$};
\node[font=\scriptsize,fill=white,inner sep=1pt] at (26,3) {$4$};
\draw[red!75!black,line width=0.6pt] (26,2) circle (0.17cm);
\node[font=\scriptsize,gray] at (0,-1.95) {0};
\node[font=\scriptsize,gray] at (4,-1.95) {4};
\node[font=\scriptsize,gray] at (7,-1.95) {7};
\node[font=\scriptsize,gray] at (11,-1.95) {11};
\node[font=\scriptsize,gray] at (15,-1.95) {15};
\node[font=\scriptsize,gray] at (19,-1.95) {19};
\node[font=\scriptsize,gray] at (22,-1.95) {22};
\node[font=\scriptsize,gray] at (26,-1.95) {26};
\node[font=\small] at (13,-2.6) {step};
\node[rotate=90,font=\small] at (-2.1,1) {coordinate $c$};
\end{tikzpicture}
\caption{The coordinates $-1,\dots,3$ of the fine vector while reading
$S=\mathtt{0101}\,\mathtt{101}\,(\mathtt{1001})^3\,\mathtt{101}\,\mathtt{1010}$ from $Te_0$. Each column shows the vector
after the given number of steps. The circled entry is the unique odd
coordinate, the token's position; it moves up for a $\mathtt{1}$ and down for a $\mathtt{0}$.}
\label{fig:pathS}
\end{figure}

\begin{proof}
By the discussion at the beginning of this section, we may assume that
$v(t-1)=e_0$, so that $p=0$ and the segment runs from $Te_0=4e_{-1}+5e_0+4e_1$.

First let $w_t = \mathtt{1}$, so the segment is a run of $S$ from $Te_0$.
Figure~\ref{fig:pathS} lists its vectors. The token stays in positions
$-1,\dots,3$, and a step between $q$ and $q+1$ changes only the coordinates $q$
and $q+1$. So the segment changes only the coordinates $-1,\dots,3$. Each fine
square is obtained from two consecutive columns of the figure by rounding
outward to even values. Hence the minimum of the lower corners and the maximum
of the upper corners over the segment are the row minima $(0,0,4,0,0)$ and row
maxima $(4,9,7,9,4)$, rounded outward to even values, that is, $(0,0,4,0,0)$
and $(4,10,8,10,4)$. Subtracting $Te_0=(4,5,4,0,0)$ from these and from the
first and last columns gives~\eqref{eq:template}. This proves (iii).

Now $v(t)=e_1$, and the last column of the figure is $(0,0,4,5,4)=Te_1=Tv(t)$,
which proves (i). The coarse square is $Q(t)=[0,\,2e_0+2e_1]$, so
$[TL(t),TU(t)]=[0,\,(8,10,16,10,8)]$. This box contains every vector between
$(0,0,4,0,0)$ and $(4,10,8,10,4)$, hence all squares of the segment, which
proves (ii).

Finally, let $w_t = \mathtt{0}$, so the segment is a run of $\bar{S}$ from $Te_0$. 
Since every $\mathtt{1}$ becomes a $\mathtt{0}$, the token's path is the one in Figure~\ref{fig:pathS} 
reflected across the row $c=0$, and the vectors can be computed from this path just as in 
Figure~\ref{fig:pathS}. Here $v(t) = 2e_0 - e_{-1}$ and $Q(t) = [-2e_{-1}, 2e_0]$, 
and (i) and (ii) are checked exactly as for $w_t = \mathtt{1}$.
\end{proof}

\paragraph{\textbf{Where two segments meet}}
A \emph{visit} of the coarse token to a position $p$ is a time $\tau$ with $p(\tau) = p$.
The \emph{incoming step} of the visit is step $\tau$, from $v(\tau-1)$ to $v(\tau)$, and its
\emph{outgoing step} is step $\tau+1$, from $v(\tau)$ to $v(\tau+1)$. 
A visit at time $0$ has
no incoming step, and a visit at the last time has
no outgoing step.
For example, in
Figure~\ref{fig:pathS} each circled entry in row
$c$ marks a visit to $c$, and its incoming and
outgoing steps are the red edges into and out of
that circle.

At a visit, the fine run passes from the segment of the incoming step to the segment of the
outgoing step at $Tv(\tau)$, whose fine token is at $2p$. 
Later it will be crucial to control what happens in the two neighboring fine coordinates $2p-1$ and $2p+1$.
For each of the two segments (incoming and outgoing), 
the following table gives the smallest interval containing the projections of all its fine squares at these two coordinates, measured from $Tv(\tau)$: 
\begin{equation}\label{eq:visit}
\begin{array}{l|cc}
  & 2p-1 & 2p+1\\ \hline
  \text{incoming segment} & [0,4] & [-4,0]\\
  \text{outgoing segment} & [-4,0] & [0,4]
\end{array}
\end{equation}
Thus, from the incoming to the outgoing segment, 
coordinate $2p-1$ can only lose and coordinate $2p+1$ can only gain. 
In particular, there is no loss above a gain in these two coordinates.

We encourage the reader to verify this, 
either from \eqref{eq:template} or directly from Figure~\ref{fig:pathS}. 
For an outgoing $\mathtt{1}$, the relevant coordinates are the rows $c=-1$ and $c=1$, 
compared with the start; for an incoming $\mathtt{1}$, they are the rows $c=1$ and $c=3$, compared with the end. 
For a $\mathtt{0}$, the same computation on the reflected path gives the same ranges. 

\subsection{Robustness within a segment}

We first record a general fact about runs whose
token stays in a bounded range.

\begin{lemma}\label{lem:within}
Consider a run in which the token stays in
positions $a,\dots,b$. If between two of its
squares a loss is possible at $j$ and a gain is
possible at $i<j$, then $a<i<j<b$.
\end{lemma}

\begin{proof}
Coordinates outside of $a, \dots, b$ never change and never hold the token, 
so they are fixed and even, and each square projects there to the same point. 
Hence $i$ and $j$ lie in $a, \dots, b$, and it remains to show that $i \neq a$ and $j \neq b$.

Since the token never goes below $a$, coordinate
$a$ changes only through steps between $a$ and
$a+1$. Each of these adds $e_{a+1}-e_a$, so $v_a$
can only decrease. The projection of a square at
$a$ has length two exactly when its step is the
incoming or outgoing step of a visit of the token
to $a$. If $v_a=h$ at that visit, then $h$ is odd,
and both steps of the visit project to
$[h-1,h+1]$ at $a$. Since $v_a$ can only
decrease, every earlier square $Q(s)$ has
$L_a(s)\ge h+1$, and every later square has
$U_a(s)\le h-1$. All other squares project at $a$
to a single point, and these points do not
increase over time. Thus a gain at $a$ is possible
only between the incoming and outgoing steps of a
single visit to $a$. Both of these steps go
between $a$ and $a+1$, so each raises coordinate
$a+1$ by one. Hence the maximum of the first
projection at $a+1$ equals the minimum of the
second, and no loss is possible at $a+1$.
Coordinates above $a+1$ are fixed and even
throughout the pair, so their projections are the
same point. This leaves no possible loss above
$a$, so $i\neq a$. The argument for $j\neq b$ is
symmetric, with the roles of gains and losses
exchanged.
\end{proof}

\begin{lemma}\label{lem:S}
The words $S$ and $\bar S$ are robust.
\end{lemma}

\begin{proof}
In the run of $S$ shown in
Figure~\ref{fig:pathS}, the token stays in
positions $-1,\dots,3$. By
Lemma~\ref{lem:within}, a loss at $j$ above a
gain at $i$ between two squares needs
$0\le i<j\le 2$.

In the first four steps, rows $1$ and $2$ of the
figure stay at their minima $4$ and $0$, so the
first four squares are fixed there at their
minima over all squares. Hence no loss at
$j\in\{1,2\}$ is possible from these squares. In
the last four steps, rows $0$ and $1$ stay at
their minima $0$ and $4$. Hence no gain at
$i\in\{0,1\}$ is possible into the last four
squares. It remains to consider two squares among
the middle steps $5,\dots,22$, which keep the
token in positions $0,1,2$, as the figure shows.
This leaves just one interior coordinate, so by
Lemma~\ref{lem:within} there is no loss above a
gain between them. This proves that $S$ is
robust.

The run of $\bar S$ is obtained from the run of
$S$ by reflecting the coordinates across $c=0$
and negating the values, up to a fixed shift.
This turns a loss at $j$ above a gain at $i$ into
a loss at $-i$ above a gain at $-j$. Hence
$\bar S$ is robust as well.
\end{proof}

\subsection{Robustness between segments}
We are now ready for the inductive step.

\begin{proposition}\label{prop:induction}
If $B_k$ is robust, then so is $B_{k+1}$.
\end{proposition}

\begin{proof}
By Lemma~\ref{lem:S}, it suffices to consider two fine squares in different
segments. Suppose that between them a loss is possible at $j$ above a possible gain at $i < j$.
Let $t < t'$ be the coarse steps of their segments.
By Lemma~\ref{lem:subst}(ii), the two fine squares lie in $[TL(t), TU(t)]$ and $[TL(t'), TU(t')]$, 
so $T(U(t')-L(t))$ is positive at $i$ and $T(L(t')-U(t))$ is negative at $j$.
Since $T$ has nonnegative entries and the $p$th
coordinate of $v$ affects only the coordinates
$2p-1$, $2p$ and $2p+1$ of $Tv$, there are $p$ and
$q$ with
\[
  U_p(t')>L_p(t),\qquad L_q(t')<U_q(t),
\]
such that $i\in\{2p-1,2p,2p+1\}$ and
$j\in\{2q-1,2q,2q+1\}$. (For odd $i$, two coarse
coordinates contribute, so at least one of them
must give a positive contribution; we take $p$ to
be such a coordinate. Likewise for $j$, with a
negative contribution.) In other words, the
possible gain at $i$ and the possible loss at $j$
between the fine squares come from a possible gain
at $p$ and a possible loss at $q$ between the
coarse squares.

Since $B_k$ is robust, the possible loss at $q$
cannot lie above the possible gain at $p$, so
$p\ge q$. On the other hand,
$2p-1\le i<j\le 2q+1$ gives $p\le q$. Hence
$p=q$. Robustness of $B_k$ does not exclude this
case, so we look more closely at the coordinate
$p$. Between the two coarse squares, both a gain
and a loss are possible at $p$. Their projections
at $p$ have even endpoints and length zero or two,
so this forces them to coincide in an interval
$[h-1,h+1]$ with $h$ odd.

\smallskip

\emph{The steps at level $h$.} List, in time
order, all coarse steps whose squares project to
$[h-1,h+1]$ at $p$. Since both $Q(t)$ and $Q(t')$
project to $[h-1,h+1]$ at $p$, both $t$ and $t'$
are on this list. Since an odd value marks the
token, the listed steps are exactly the incoming
and outgoing steps of the visits of the token to
$p$ with $v_p=h$. We call the segments of the
listed steps \emph{listed segments}.

\begin{claim}
At $2p-1$, every value in the projections of the
fine squares of an earlier listed segment is
greater than or equal to every such value of a
later listed segment; at $2p+1$, it is less than
or equal to every such value.
\end{claim}

In words, the claim extends~\eqref{eq:visit} from the two segments of a single visit to all listed segments: 
from earlier to later listed segments, coordinate $2p-1$ can only lose and coordinate $2p+1$ can only gain. 
The claim finishes the proof: between our two fine squares, no gain is possible at $2p-1$ and no loss
is possible at $2p+1$. So $i\ne 2p-1$ and $j\ne 2p+1$, which leaves no room for $i<j$ in $\{2p-1,2p,2p+1\}$.

It remains to prove the claim. Both comparisons in the claim are transitive, 
so it suffices to check consecutive entries of the list. 
In time order, the list runs through the visits to $p$ with $v_p = h$; 
only a visit at time $0$ lacks an incoming step, and only a visit at the last time lacks an outgoing step. 
So two consecutive entries are either the incoming and outgoing steps of one visit, 
or the outgoing step of one visit and the incoming step of the next visit with $v_p=h$. 
In the first case the claim follows directly from~\eqref{eq:visit}.

Now take the outgoing step of a visit at time $\tau$ and the incoming step of the next visit
with $v_p=h$, at time $\tau' > \tau$. 
Write $v=v(\tau)$ and $v'=v(\tau')$, so $v_p=v'_p=h$. 
We first compare $v$ and $v'$ near $p$, and then pass to the fine squares. 
Between the two visits, the value at $p$ never
equals $h$, since an odd value marks the token
and $\tau'$ is the next visit with $v_p=h$. As it
changes by at most one per step, it stays strictly
on one side of $h$. Hence the outgoing step at
$\tau$ and the incoming step at $\tau'$ change
coordinate $p$ with opposite signs. In terms of
the token, these two steps move it in the same direction,
both up or both down, so one of them goes between
$p$ and $p+1$ and the other between $p-1$ and $p$.
For example, in Figure~\ref{fig:pathS}, between
the visits to $1$ with value $5$ at times $5$ and
$9$, the token leaves $1$ downward to $0$ and
later arrives at $1$ downward from $2$. The first
of these visits is a touching, where the token
arrives from below and returns below, while the
second is a crossing. 
The squares of the outgoing step at $\tau$ and the incoming step at $\tau'$ both project to
$[h-1,h+1]$ at $p$, so between them a loss and a
gain are possible at $p$.

Since $B_k$ is robust, no gain is possible at
$p-1$ and no loss is possible at $p+1$. We use
this to compare $v$ and $v'$ at these two
coordinates.
At $p-1$, the step that does not use $p-1$
projects to a point, and the other one to an
interval of length two. If the outgoing step goes
between $p-1$ and $p$, the earlier projection is
$[v_{p-1}-2,\,v_{p-1}]$ and the later one is the
point $v'_{p-1}$; otherwise the earlier one is the
point $v_{p-1}$ and the later one is
$[v'_{p-1},\,v'_{p-1}+2]$. 
In either case, no gain at $p-1$ and, by the same
argument, no loss at $p+1$ give
\[
  v'_{p-1}\le v_{p-1}-2,\qquad
  v'_{p+1}\ge v_{p+1}+2.
\]

Now we pass to the fine squares. Since
$v_p=v'_p$, the bounds above give
\begin{align*}
  (Tv')_{2p-1} &= 4(v'_{p-1}+v'_p)
    \le 4(v_{p-1}-2+v_p) = (Tv)_{2p-1}-8,\\
  (Tv')_{2p+1} &= 4(v'_p+v'_{p+1})
    \ge 4(v_p+v_{p+1}+2) = (Tv)_{2p+1}+8.
\end{align*}
Recall that~\eqref{eq:visit} measures the
outgoing segment at $\tau$ from $Tv$, and the
incoming segment at $\tau'$ from $Tv'$. So at
$2p-1$, every value in the projections of the fine
squares of the outgoing segment at $\tau$ is at
least $(Tv)_{2p-1}-4$, and every such value of the
incoming segment at $\tau'$ is at most
\[
  (Tv')_{2p-1}+4\le (Tv)_{2p-1}-4 .
\]
Hence every value of the earlier segment is
greater than or equal to every value of the later
one at $2p-1$, and symmetrically at $2p+1$ it is
less than or equal. This completes the proof of
the claim, and therefore of the proposition.
\end{proof}

Since $B_0$ is robust, Proposition~\ref{prop:induction} and induction show that $B_k$ is robust for every $k$, 
so $A(B_k)$ is $I_2$-free by Lemma~\ref{lem:robust}.

\subsection{Counting rows}
For $k\geq 1$, run $B_k$ from $T^{k-1}e_0$, so that $B_{k+1}$ is
run from $T$ applied to the start of $B_k$.
Let
\[
  L^{(k)}=\min_t L(t),\qquad U^{(k)}=\max_t U(t),
\]
with minimum and maximum taken coordinatewise over all steps $t$ of $B_k$. 
In words, $L^{(k)}$ is the smallest lower corner and $U^{(k)}$ the largest upper corner, 
coordinate by coordinate, over all squares of $B_k$. Every $v(t)$ lies in a square, 
so $L^{(k)}\le\uv$ and $\ov\le U^{(k)}$. 

By Section~\ref{sec:construction}, all columns of $A(B_k)$ have the same number of $\mathtt{1}$s.
In column $0$ the number of $\mathtt{1}$s is $\sum_i\bigl(T^{k-1}e_0-\uv\bigr)_i$ and the number
of $\mathtt{0}$s is $\sum_i\bigl(\ov-T^{k-1}e_0\bigr)_i$. 
So in every column the number of $\mathtt{1}$s is at most $\sum_i\bigl(T^{k-1}e_0-L^{(k)}\bigr)_i$ and the
number of $\mathtt{0}$s at most $\sum_i\bigl(U^{(k)}-T^{k-1}e_0\bigr)_i$.

The word $B_1=S$ is the segment of the single step of $B_0$, 
so by Lemma~\ref{lem:subst}(iii) with $p=0$, measured from its start,
\[
  \sum_i\bigl(e_0-L^{(1)}\bigr)_i=4+5=9,
  \qquad
  \sum_i\bigl(U^{(1)}-e_0\bigr)_i=5+4+10+4=23 .
\]

By Lemma~\ref{lem:subst}(ii), every square of
$B_{k+1}$ lies in $[TL^{(k)},TU^{(k)}]$, so
$L^{(k+1)}\ge TL^{(k)}$ and
$U^{(k+1)}\le TU^{(k)}$. Since $T$ has column sums
$13$, this gives
\[
  \sum_i\bigl(T^ke_0-L^{(k+1)}\bigr)_i
  \le\sum_i\bigl(T(T^{k-1}e_0-L^{(k)})\bigr)_i
  =13\sum_i\bigl(T^{k-1}e_0-L^{(k)}\bigr)_i,
\]
and likewise for the $\mathtt{0}$s. Hence in every column
of $A(B_k)$ the number of $\mathtt{1}$s is at most
$9\cdot13^{k-1}$ and the number of $\mathtt{0}$s at most
$23\cdot13^{k-1}$, so $A(B_k)$ has at most
$32\cdot13^{k-1}$ rows. This completes the proof
of Theorem~\ref{thm:blocks}.

%==============================================================================
\section*{Declaration of Use of AI}\label{sec:remarks}
%==============================================================================

The original construction behind Theorem~\ref{thm:main} was found by a large language
model (LLM). The authors simplified it into the present form, using binary matrices, and verified
all proofs. LLMs were also used in proofreading the manuscript. The authors take full responsibility for
all mathematical content of the paper.

%==============================================================================

\end{document}